\documentclass[runningheads]{llncs}
\usepackage[T1]{fontenc}
\usepackage{graphicx,booktabs,amsmath,amssymb,microtype,url}
\usepackage{algorithm,algpseudocode,tabularx,multirow}
\usepackage[hidelinks]{hyperref}
\usepackage{placeins}

\AddToHook{env/table/begin}{\setlength{\belowcaptionskip}{4pt}}
\newcommand{\system}{\textsc{FloorOpt}}

\newcommand{\A}{\operatorname{area}}
\newcommand{\pos}[1]{\left[#1\right]_{+}}
\newcommand{\ind}[1]{\mathbf{1}\{#1\}}

\newcommand{\HumanExplicitN}{190}
\newcommand{\HumanNoChoiceN}{10}
\newcommand{\HumanAgreementAlpha}{0.35}
\newcommand{\HotelVotesOpt}{65}
\newcommand{\HotelVotesAgent}{32}
\newcommand{\ResidentialVotesOpt}{42}
\newcommand{\ResidentialVotesAgent}{51}
\newcommand{\TotalVotesOpt}{107}
\newcommand{\TotalVotesAgent}{83}
\newcommand{\HotelVoteShareOpt}{67.0}
\newcommand{\ResidentialVoteShareOpt}{45.2}
\newcommand{\TotalVoteShareOpt}{56.3}
\newcommand{\HotelPreferenceP}{0.0414}
\newcommand{\TotalPreferenceP}{0.268}

\begin{document}
\raggedbottom
\title{FloorOpt: Interpretable Optimization for\texorpdfstring{\\}{ }Whole-Floor Architectural Design}
\titlerunning{FloorOpt: Whole-Floor Architectural Optimization}
\author{Ewsey Obzherin\inst{1,2} \and
Mikhail Kuznetsov\inst{1,3} \and
Denis Bobkov\inst{1,3} \and
Anastasia Antsiferova\inst{1} \and
Valentin Khrulkov\inst{1} \and
Art Prosvetov\inst{1} \and
Andrey Kuznetsov\inst{1}}
\authorrunning{E. Obzherin et al.}
\institute{FusionBrain \and
Moscow Independent Research Institute of Artificial Intelligence \and
Higher School of Economics}
\hypersetup{
  pdftitle={FloorOpt: Interpretable Optimization for Whole-Floor Architectural Design},
  pdfauthor={Ewsey Obzherin, Mikhail Kuznetsov, Denis Bobkov, Anastasia Antsiferova, Valentin Khrulkov, Art Prosvetov, Andrey Kuznetsov}
}
\maketitle
\setlength{\tabcolsep}{3.5pt}
\begin{abstract}
Whole-floor design couples unit programs, circulation, rooms, openings and engineering resources. We present \system{}, a vector optimization framework that connects these architectural decisions through interpretable objectives, discrete candidate selection and shared-resource coordination. It produces typed unit polygons or complete residential and hotel floors across diverse outlines. Separate comparisons with an archived image-diffusion system and a tool-using agent examine geometric control and architectural quality. Human preferences, component ablations and computational studies identify measurable advantages, design trade-offs and limits of applicability.
\end{abstract}

\section{Introduction and Contributions}
A floor coordinates apartments or hotel units with shared circulation, shafts and facade. An entrance changes common access; a bathroom consumes capacity needed elsewhere. These dependencies make the complete floor the appropriate design object.

We study generation at the intersection of mathematics and architectural design: intent defines criteria, geometry makes them measurable, and optimization coordinates choices. Area mismatch, narrow sections and facade consumed by circulation retain recognizable design meanings.

\begin{figure}[t]
\centering\includegraphics[width=\textwidth]{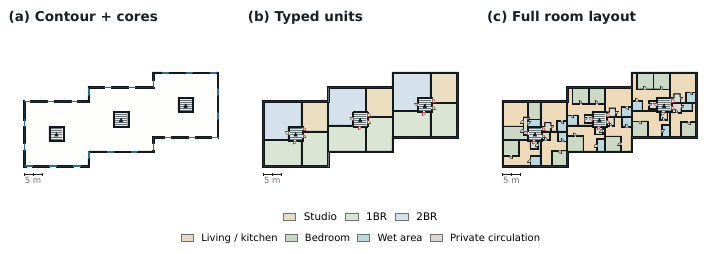}
\caption{One supplied stepped contour with three cores, its typed-unit partition, and the completed floor with functional room colors. Polygon and full modes share geometry but deliver different design contracts.}
\label{fig:progression}
\end{figure}

\system{} constructs unit shells and complete room layouts (Fig.~\ref{fig:progression}). A model-agnostic LLM compiles human briefs while supplied geometry remains authoritative. Our contributions are:
\begin{enumerate}
\item A whole-floor formulation with typed-unit and complete-room outputs, coordinating coverage, functional programs, access, openings and enabled engineering constraints.
\item A structured algorithm combining finite access hypotheses, DP/MILP shell selection, room refinement and capacity-constrained resource assignment, with bounded feedback from failed room construction.
\item An evaluation separating shell geometry from complete-floor quality, combining generative and agent comparisons, architectural criteria, human preference, ablations and measured computational limitations.
\end{enumerate}

\section{Related Work}
\paragraph{Whole floors and architectural optimization.}
The review by Weber et al.~\cite{weber2022review} spans several design levels. Jansen et al.~\cite{jansen2023pointblock} connect tower massing, floor distribution and apartment design. Fan et al.~\cite{fan2023modular} arrange modular flats and traffic cores with a two-stage genetic algorithm; Zhou et al.~\cite{zhou2025aggregation} aggregate represented dwelling units and cores using genetic orientation search and cooperative deep Q-learning. MCTS-based spatial agents also address complex high-rise plans~\cite{su2024mcts}; these are not general LLM tool-use agents. Whole-floor and hierarchical generation are therefore precedents, not novelty claims here.

Topology--geometry separation~\cite{medjdoub2000}, residential synthesis~\cite{merrell2010}, hierarchical MIQP~\cite{wu2018miqp}, constraint/genetic search~\cite{laignel2021} and differentiable Voronoi layouts~\cite{wu2024voronoi} establish mathematical approaches to layout. Our focus is their coordination across unit distribution, room refinement and competing floor-wide resources.

\paragraph{Learned and language-assisted generation.}
RPLAN and Graph2Plan support learned room-layout generation~\cite{wu2019rplan,hu2020graph2plan}. HouseDiffusion produces vector room/door loops, including non-Manhattan geometry~\cite{shabani2023housediffusion}; Cons2Plan supports conditional vector generation~\cite{hong2024cons2plan}; FML unifies conditioning through markup and next-token prediction~\cite{shiohara2026fml}. MSD explicitly exposes the multi-apartment building-complex problem~\cite{vanengelenburg2025msd}, and constrained diffusion addresses accessible multi-occupancy floors~\cite{zhang2025multioccupancy}. Language-assisted design has precedents~\cite{feng2023layoutgpt,zong2026housetune}. Our archived raster baseline is a particular FLUX-associated system~\cite{bfl2025kontext}, not an evaluation of these specialized methods or of diffusion as a class.

\paragraph{Architectural quality and positioning.}
Neufert's \emph{Architects' Data}~\cite{neufert2012}, spatial-use evaluation~\cite{weber2024hypergraph} and evidence-based housing assessment~\cite{zelenko2025} connect dimensions and organization to use. \system{} does not claim the first vector representation, staged pipeline or interpretable objective. Its contribution is an implemented whole-floor contract linking exact finite-set selection to functional refinement and global resource coordination, evaluated separately from external architectural judgment.

\section{Problem Formulation}
The input is a metric polygonal outline $B$, fixed geometry $F$ and a typed functional program. $F$ includes supplied cores, protected structure, occupied regions and prescribed circulation. Access hypothesis $q$ adds circulation $C_q$ and, where requested, core geometry $K_q$. For type $t$, the brief specifies count $n_t$, area interval $[a_t^-,a_t^+]$, target area $a_t^*>0$ and room-type multiset $P_t$. Polygon mode returns connected unit shells $U_i$, types $\tau_i$ and entrances subject to
\begin{equation}
\begin{gathered}
\Omega_q=B\setminus(F\cup C_q\cup K_q),\quad
\A\!\left(\Omega_q\triangle\bigcup_iU_i\right)=0,\\
\A(U_i\cap U_j)=0\ (i\ne j),\qquad
\sum_i\ind{\tau_i=t}=n_t.
\end{gathered}
\label{eq:contract}
\end{equation}
Each shell satisfies $a_{\tau_i}^-\le\A(U_i)\le a_{\tau_i}^+$. Full mode additionally partitions it into nonoverlapping connected rooms with multiset $P_{\tau_i}$, assigns doors and windows to owners, and satisfies enabled route and capacity conditions. A complete solution projects to a shell solution; the reverse is not guaranteed. A unit may represent an apartment, hotel guest module or technical module. Office zoning can use the same program interface, but is not part of the paired evaluation.

The interface accepts geometry rather than an alphabet of rectangular or L-shaped templates: convex and concave outlines, courtyards, oblique or rotated wings, varying depth and multiple cores. Straight, bent, branched and ring corridors, core halls and sectional arrangements cover a broad range of common floor typologies. Local construction frames and optional structural axes avoid a compulsory world raster. Completion remains candidate-family dependent.

Conditions govern admission; preferences rank valid choices. External criteria assess additional properties, including stronger circulation-width recommendations.

\section{FloorOpt: Algorithm and Objectives}
\label{sec:method}
\subsection{From the brief to geometric alternatives}
\begin{figure}[t]
\centering\includegraphics[width=\textwidth]{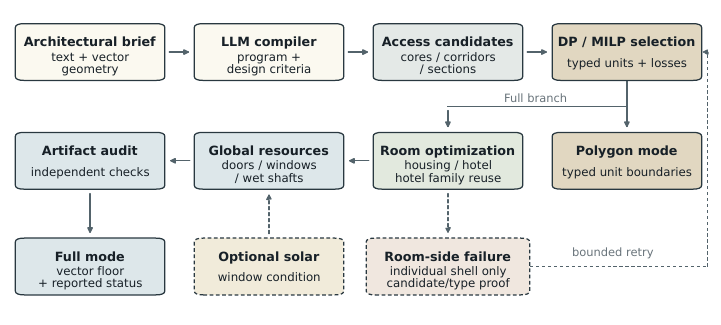}
\caption{The full FloorOpt pipeline: DP/MILP selection, bounded individual-shell feedback and separate native status/artifact audit. Solar exposure is an optional opening-placement condition.}
\label{fig:pipeline}
\end{figure}

The language interface (Fig.~\ref{fig:pipeline}) compiles typed programs, intervals and resource policies; prepared JSON can bypass it. After metric calibration, geometry is immutable. Bounded access hypotheses respect fixed structure and circulation. Access contacts establish local frames and station subdivisions. Geometric admission precedes ranking.
A type-matched shell cut requires exhausting all admitted room families; timeouts and group-only failure never justify it. Generation stops at export, failure without a justified retry, or budget exhaustion. Unserved required resources fail strict validity; optional deficits are reported. The audit never modifies generation.

\begin{algorithm}[t]
\caption{FloorOpt whole-floor generation and bounded completion feedback}
\label{alg:floor}
\begin{algorithmic}[1]
\Require Calibrated fixed geometry, compiled brief, mode and search budgets
\State Validate input; run necessary area/resource prechecks; initialize exclusions
\For{each bounded shell/rebuild attempt}
 \State Construct/rank finite access hypotheses and local-frame candidates
 \State Select shells by native interval DP or MILP; reconcile if enabled
 \State Validate shell geometry, program and native solution status
 \State \textbf{if} shell selection fails: \Return recorded shell failure/limit status
 \If{polygon mode}
  \State Export shells, compute final-artifact audit; \Return result and statuses
 \EndIf
 \State Construct/rank rooms, using checked hotel reuse when compatible
 \If{room construction fails}
  \State \textbf{if} justified new cut and budget remain: exclude key; \textbf{continue}
  \State \Return recorded completion failure
 \EndIf
 \State Host doors/windows, with optional solar placement; assign global services
 \State Export full result; compute native status and independent artifact audit
 \State \Return result, strict-validity status and audit evidence
\EndFor
\State \Return recorded search/rebuild-limit failure
\end{algorithmic}
\end{algorithm}

\subsection{Finite selection by DP and MILP}
Candidate $V_j$ has type $t_j$ and atomic-cell incidence $\mathcal G_j$. Binary $x_j$ selects it; $u_k$ marks residual cell $G_k$:
\begin{equation}
\begin{gathered}
\min_{x,u}\ \sum_jc_jx_j+\lambda_{\rm res}\sum_k\A(G_k)u_k,\\
\sum_{j:k\in\mathcal G_j}x_j+u_k=1,\qquad
\sum_{j:t_j=t}x_j=n_t,\qquad x_j,u_k\in\{0,1\}.
\end{gathered}
\label{eq:selection}
\end{equation}
Each fixed entrance anchor must belong to exactly one selected candidate. General populations use SciPy MILP~\cite{virtanen2020scipy}; residuals support search, but final geometry must satisfy the original program and coverage.

With one type and no fixed entrance anchors, native DP first retains candidates covering consecutive whole station columns within one access strip. Its recurrence is
\begin{equation}
D(b,k)=\min_{j:\operatorname{end}(j)=b}
\{D(\operatorname{start}(j),k-1)+c_j\},\qquad D(0,0)=0.
\label{eq:dp}
\end{equation}
Other initial states are infinite. Strip solutions combine by count knapsack and are backtracked for complete cover. Count-bounded single-strip work is $O((m+s)n)$ for $m$ arcs, $s$ stations and count $n$. Exactness concerns this interval subset, potentially excluding joint candidates. Mixed types or unsuccessful interval cover use MILP. Optional face-ownership MILP enforces connected ownership with access-rooted flow and rechecks areas after refinement.

\emph{Structured DP} is a distinct dispatcher. It certifies disjoint atoms and candidate/incidence equivalence, accounts for the entire pool through bounded noninterval-exception enumeration, and tracks type counts and anchor masks. Exactness requires completed enumeration with unchanged costs, rows and residual semantics; unsupported constraints or exceeded budgets fall back to MILP. Count states grow as $\prod_t(n_t+1)$, augmented by exception and anchor subsets.

\subsection{Rooms, openings and shared resources}
Full mode constructs room alternatives under domestic or hotel access policies. Compatible hotel geometry/program/entrance classes reuse transformed prototypes, with instance checks and fresh-solve fallback. Doors and windows are hosted on the resulting ownership.

The optional solar condition supplies location, date, true north, aperture elevation and obstacle volumes. NOAA solar positions~\cite{noaaSolar} and obstacle-ray tests rank planned-window positions by continuous direct-sun visibility. Rooms, aperture widths/counts and physical windows stay fixed; exposure targets are assessed separately from shell-MILP constraints.

For wet endpoint $e$, route options $\mathcal R_e$ respect compatibility, obstacles and declared length limits. Route selection $x_k$, missing-demand $u_e$ and unit--source activation $z_{is}$ are binary:
\begin{equation}
\begin{gathered}
\min\ \sum_kL_kx_k+M\sum_eu_e,\quad M=(|\mathcal E|+1)(L_{\max}+1),\\
\sum_{k\in\mathcal R_e}x_k+u_e=1,\quad x_k\le z_{i(k),s(k)},\\
\sum_{k:h(k)=h}x_k\le b_h,\quad
\sum_{k:s(k)=s}x_k\le b_s^{\rm end},\quad
\sum_i\ell_i^{\rm load}z_{is}\le b_s^{\rm unit}.
\end{gathered}
\label{eq:resources}
\end{equation}
Here $L_{\max}=\max(\{L_k\}_k\cup\{0\})$ bounds finite nonnegative candidate-route lengths, so coverage dominates length at optimality. Capacity rows apply when declared; required sources receive a usage lower bound. Endpoint capacity and per-unit load resolve conflicts missed by independent nearest-shaft choices.

\subsection{Architectural objectives with implemented coefficients}
The following coefficients reproduce the strict shell and default room policies in the component experiments. They are engineering choices, not architectural norms. For area $a_j>0$, perimeter $p_j$, access-aligned breadth $f_j$ and positive targets, the base interval-candidate cost is
\begin{equation}
\begin{aligned}
c_j^0={}&\underbrace{2|a_j/a_t^*-1|}_{\text{area fit}}
+\underbrace{0.38\frac{|f_j-f_t^*|}{\max(f_t^*,\Delta)}}_{\text{breadth fit}}\\
&+\underbrace{0.04\pos{p_j/\sqrt{a_j}-4.2}+S_j}_{\text{boundary and usable shape}}.
\end{aligned}
\label{eq:shell-cost}
\end{equation}
$\Delta>0$ is station spacing. Breadth is a construction proxy, not measured exterior frontage. Area intervals stay hard: two valid partitions can trade closer target areas against more usable proportions. The shape term is
\begin{equation}
\begin{gathered}
S_j=\mathbf w_S^{\mathsf T}\boldsymbol\phi_j,\\
\mathbf w_S=(.80,.74,.35,.22,.18,.15,.36,.24,.34,.28,.30).
\end{gathered}
\label{eq:shape-cost}
\end{equation}
Features measure aspect, width deficit, rectangularity, compactness, reflex detail, short edges, pinch, depth, depth variation, breadth/depth and contact fragmentation. Normalized deficits favor usable shapes without restricting outlines. Unsampled profiles leave pinch/depth variation inactive; definitions are in the ledger.

For admitted room partitions, the implemented ranking is
\begin{equation}
\begin{aligned}
L_R={}&1.50E_A^R+8E_\rho+8(1-o_{10})+1.5s_e+.15D_r\\
&+4D_g+.75D_m+5r_C+.12d_T-.10r_D\\
&+h_F-\eta_H+P_W+P_{\rm family}.
\end{aligned}
\label{eq:room-cost}
\end{equation}
Here $E_A^R=\sum_r|\A(R_r)/\A(U)-\omega_r/\sum_s\omega_s|$ balances positive conditioned room targets. $E_\rho$ and $D_r$ are area-weighted aspect excess and rectangularity deficit; $o_{10}$ measures internal-wall orthogonality, $s_e$ short edges, and $D_g,D_m$ generated/mixed acute-angle deficits. Circulation share $r_C$, access-tree depth $d_T$ and direct-root fraction $r_D$ favor economical movement. Hallway facade share $h_F$ and habitable share $\eta_H$ reserve frontage and area for occupied rooms. $P_W$ measures whole-window width deficit; $P_{\rm family}$ is a recorded construction-family preference. Required access, dimensions and opening ownership remain independent admission conditions.

\begin{table}[t]
\caption{Other objective families; full definitions are in the method ledger.}
\label{tab:objective-families}\centering\small
\begin{tabularx}{\textwidth}{@{}p{27mm}X@{}}
\toprule Stage & Components and architectural purpose\\
\midrule
Access/floor ranking & Core connection, access-component mismatch, corridor area/length and facade use, area/shape errors.\\
Shell conditioning & Aperture deficit, window/anchor opportunity, source distance, joint complexity: serviceable units.\\
Ownership & Ownership/area drift and boundary length/detail: coherent face reconciliation.\\
Program matching & Area/axis, entrance, shape, window and wet-demand mismatch: suitable program placement.\\
Room conditioning & Structural-axis alignment, wet proximity/route length, unserved demand: coordinated walls and services.\\
\bottomrule
\end{tabularx}
\end{table}
Cost $c_j$ includes enabled shell terms. Facade anchors indicate opportunity, not daylight. Missing sources reject required service or penalize preferred service. Stages preserve validity priorities rather than one monolithic objective.

\FloatBarrier
\section{Experimental Setup}
\label{sec:setup}
Apartment shells are compared with an archived image-diffusion collection on
21 authored requests and ten real contours; complete floors with a tool-using
GPT-5.6 SOL agent on 20 hotel and 20 residential requests. Each comparison
shares its external outline and program, expressed through method-specific
raster, tool or optimization inputs. A common auditor evaluates saved vectors
without snapping them to FloorOpt's representation.

\paragraph{Diffusion baseline.}
We fine-tune FLUX.1-Kontext-dev with rank-16 LoRA on 3,158 floor plans derived
from MSD, using 542 validation examples for checkpoint selection. The model
takes a raster image of the building outline and available structural elements,
together with a text prompt specifying apartment counts and types. It generates
a color-coded partition into apartments and common circulation, without
internal apartment layouts. We generate a single $1024\times1024$ image per
request using 28 sampling steps and a guidance scale of 2.5. Outputs are
quantized to a fixed semantic palette and converted into typed polygons through
connected-component extraction and boundary tracing for geometric evaluation.
Evaluation contours are disjoint from the fine-tuning and validation sets.

The full-floor collection includes linear, U-, H- and Z-shaped hotels,
central-core towers and rotated multisection buildings. Its largest hotel
contains 41 guest units, two technical modules and 125 rooms. Hotel areas
range from 109 to 1267\,m$^2$; residential cases contain four to eight
apartments on 368--672\,m$^2$ floors. These observed examples do not imply a
universal completion rate.

For the exported partition $P$, the auditor measures missing area within the
supplied domain $B$, area outside $B$, and overlap between separately owned
regions. Common circulation and overlapping fixed annotations are each
unioned before evaluation. Full-floor partition tests use an area tolerance
of $10^{-4}$\,m$^2$. Program matching requires the exact multiset of typed
room profiles within units, as well as the requested unit count.

Raster-derived shell interiors may leave wall bands. We therefore report
uncovered area beyond a fixed 0.15\,m dilation of the exported geometry,
normalized by floor area. This measurement allowance does not edit the
output. Unit rectangularity is the ratio of polygon area to its minimum
rotated bounding rectangle, averaged within each floor before reporting the
dataset median. Architectural diagnostics are defined separately in
Sect.~\ref{sec:architectural-criteria}; they are not regulatory approval.

Five raters compare all 40 full-floor pairs in varying display order:
\HumanExplicitN{} explicit preferences and \HumanNoChoiceN{} no-choice responses.
The analysis unit is the floor, with its explicit-vote majority, not a vote.
Nominal Krippendorff's $\alpha=\HumanAgreementAlpha$ treats no-choice responses
as missing preferences. The export documents neither evaluator credentials
nor a blinding protocol.

Incomplete archived timing traces, compute environments and agent budgets
preclude controlled end-to-end baseline runtime comparisons. Component studies freeze inputs and
candidates, retain hard validators, and time construction separately from
selection. Single-threaded shared-CPU measurements support stage-level claims.

\section{Comparative Evaluation}
\label{sec:evaluation}
\subsection{Apartment shells: comparison with image diffusion}
The supplied FLUX Kontext-associated collection~\cite{bfl2025kontext}, including vectorization, is assessed at shell resolution; private rooms are not required outputs.

\begin{table}[htb]
\caption{Shell outputs on shared requests. Error and residual are medians;
rectangularity is the median floor-mean unit ratio.}
\label{tab:shell-comparison}
\centering\small
\begin{tabular}{@{}llrrrr@{}}
\toprule Set & Method & Exact count & Count error & Residual\,\% & Rect.\\
\midrule
Authored & FloorOpt & 21/21 & 0 & 0.00 & 0.988\\
& Image diffusion & 2/21 & 4 & 1.25 & 0.901\\
Real contours & FloorOpt & 10/10 & 0 & 0.00 & 0.927\\
& Image diffusion & 1/10 & 1.5 & 1.83 & 0.817\\
\bottomrule
\end{tabular}
\end{table}

FloorOpt preserves every apartment count and covers the domain; the image baseline preserves three counts and leaves larger residuals. This supports explicit program/coverage constraints, while rectangularity alone does not establish usability. Real-contour preprocessing regularizes annotations by 0.02--0.19\,m. Narrow circulation remains possible despite exact count and cover.

\begin{figure}[htb]
\centering\includegraphics[width=\textwidth]{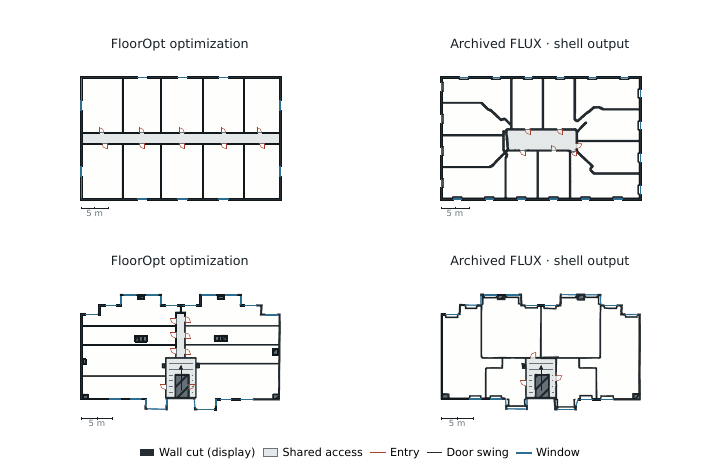}
\caption{Shell-level examples under common external requests. Both methods
use the same display convention within each pair; all cases contribute to
Table~\ref{tab:shell-comparison}.}
\label{fig:diffusion}
\end{figure}

\subsection{Complete floors: comparison with GPT-5.6 SOL}
The agent comparison requires complete typed room partitions, with both generated and prescribed hotel circulation. Lift requests mean represented equipment, not empty core reserves.

Both methods preserve the exact room programs on 40/40 floors. Partitions
are valid on 40/40 FloorOpt floors and 39/40 agent floors. Explicitly requested
hotel lifts are represented in 12/12 FloorOpt cases and 0/12 agent cases.
These are checks of mandatory requirements, not measures of architectural
quality; the latter are evaluated separately below.

\begin{figure}[htb]
\centering\includegraphics[width=\textwidth]{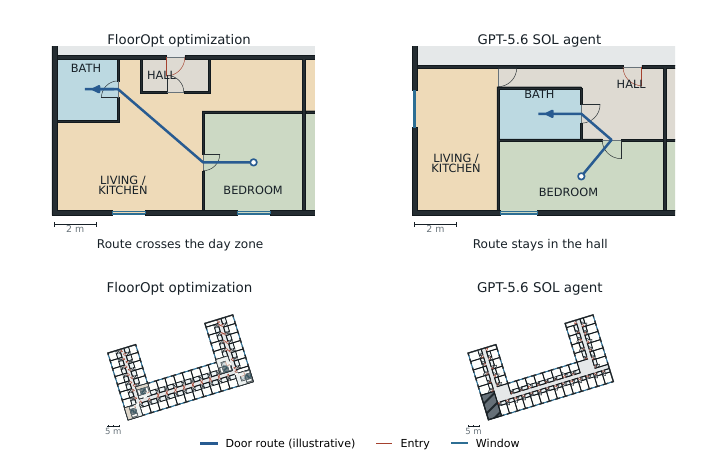}
\caption{Enlarged housing unit: door routes cross the day zone (FloorOpt)
or hall (agent), illustrating connectivity, not clearance. Below: full hotel
floors. Scales match within pairs.}
\label{fig:agents}
\end{figure}
\FloatBarrier

\subsection{Architectural criteria and human preference}
\label{sec:architectural-criteria}
We recompute diagnostics from converted plans; floor scores, code and configurations
accompany the supplement. Table~\ref{tab:defined-criteria} separates building types.
No aggregate mixes domestic assumptions with hotel programs or penalizes
unrequested storage.

\paragraph{Three distinct relations.}
Wet adjacency need not imply door reachability; reachability need not imply privacy.
Let $G_D$ connect rooms through drawn doors. A private night route from bedroom $b$
to bathroom $s$ permits only unit-circulation rooms $\mathcal C_i$ as intermediate vertices:
\[
\exists\,p:b\leadsto s,\qquad
V(p)\setminus\{b,s\}\subseteq\mathcal C_i.
\]
A direct ensuite passes. This is a privacy preference, not mere reachability.
The bath--hall indicator instead asks whether a bathroom has at least one door
to circulation; it neither forbids an additional day-room door nor establishes
ensuite suitability. Kitchen--bath proximity requires parallel-wall projected
overlap of at least 0.30\,m across at most 0.30\,m. Reported only for housing, it is an installation
\emph{opportunity}, not a verified shaft connection; Eq.~\ref{eq:resources}
addresses the latter's route and capacity conditions.

\begin{table}[htb]
\caption{Architectural diagnostics (\%): mean within-floor pass shares on
common measurable floors ($n$). F: FloorOpt; A: agent.}
\label{tab:defined-criteria}\centering\small
\begin{tabular}{@{}lrrr@{\hspace{5mm}}rrr@{}}
\toprule & \multicolumn{3}{c}{Hotels} & \multicolumn{3}{c}{Residential}\\
Diagnostic & $n$ & F & A & $n$ & F & A\\
\midrule
Common-corridor width & 20 & 100 & 95 & 20 & 40 & 100\\
Bath--hall door & 20 & 100 & 100 & 20 & 29 & 100\\
Private night route & 19 & 100 & 95 & 20 & 16 & 85\\
Kitchen--bath wall proxy & --- & --- & --- & 20 & 89 & 56\\
Bedroom envelope proxy & 19 & 100 & 100 & 20 & 100 & 84\\
\bottomrule
\end{tabular}
\end{table}

The width check uses mitred opening (5\% narrow-area allowance, 0.02\,m tolerance):
1.4\,m, or 1.6\,m when a perimeter/area length proxy exceeds 40\,m.
Width scores are per-floor shares of measured common-corridor polygons passing
this rule, averaged over 20 floors per domain in Table~\ref{tab:defined-criteria}.
The bedroom proxy compares its bounding rectangle with a Neufert-inspired
$2.60\times3.10$\,m scheme~\cite[p.~157]{neufert2012}; a concave room can pass
without containing that scheme, so we do not call it furniture fit.

Residential FloorOpt achieves wet proximity in 94/106 units, but only 17/106
versus 94/106 agent units give \emph{all} bedrooms a private night route.
Every bedroom has some bathroom path (144/144 in both methods).
Day-room transit remains admissible (Fig.~\ref{fig:agents}): circulation-area/depth
ranking and bounded room-family shortlists do not guarantee this condition.
Bedroom-dependent hotel checks omit one unlabeled floor. The separate
30-floor historical audit remains supplementary.

\paragraph{Human preference.}

\begin{table}[htb]
\caption{Human preference: 40 pairs, five raters each. F: FloorOpt; A: agent.
Vote shares omit ten no-choice responses; floor wins use explicit-vote majorities.}
\label{tab:architecture}
\label{tab:human}
\centering\small
\begin{tabular}{@{}lrrr@{}}
\toprule
Domain & Votes F / A & FloorOpt share & Floor wins F / A\\
\midrule
Hotels & \HotelVotesOpt{} / \HotelVotesAgent{} & \HotelVoteShareOpt\% & 15 / 5\\
Residential & \ResidentialVotesOpt{} / \ResidentialVotesAgent{} & \ResidentialVoteShareOpt\% & 9 / 11\\
All floors & \TotalVotesOpt{} / \TotalVotesAgent{} & \TotalVoteShareOpt\% & 24 / 16\\
\bottomrule
\end{tabular}
\end{table}

FloorOpt wins 15/20 hotel pairs and 24/40 pairs overall. Two-sided exact
binomial tests of floor wins against equal preference give $p=\HotelPreferenceP$
for hotels and $p=\TotalPreferenceP$ overall. The hotel subset favors FloorOpt
on the studied tasks, but the overall result does not establish statistically
supported general superiority. Residential preferences favor the agent on
11/20 floors. Agreement is limited ($\alpha=\HumanAgreementAlpha$), so the
preference results should be read alongside the architectural diagnostics.

\section{Ablations and Efficiency}
\label{sec:ablations}
\subsection{Interpretable objective components}
The component study fixes four outline families, four requested counts
(12, 24, 36, 48) and five seeded draws per stratum: 80 floors. Each shell arm selects from the same admissible population,
removing area, frontage or composite shape preference individually. Room
arms rank retained alternatives within the baseline shells, removing
semantic area, circulation or soft shape preference. Construction biases and hard constraints remain unchanged. A shell pair requires valid exact cover and counts in both arms. A room pair additionally requires a valid alternative for every unit of the fixed baseline shells. This admits 58 shell pairs (20 rectangular, 12 trapezoidal, 20 stepped, six rotated) and 43 room pairs (20 rectangular, four trapezoidal, 19 stepped). The compared arms have no admission discordance. Failed or incomplete cases are retained outside the quality denominator, not counted as zero effects.

\begin{table}[htb]
\caption{Paired change after removing one preference. Mean and sample
standard deviation include zero effects. Area/frontage errors and
circulation share use percentage points; shape uses its dimensionless
composite scale. Numerically unchanged effects count as zero.}
\label{tab:component-ablations}
\centering\small
\begin{tabular}{@{}llrrr@{}}
\toprule Removed term & Metric & Mean $\Delta$ & SD & Zero pairs\\
\midrule
Shell area & Area error, pp & +9.31 & 6.70 & 1/58\\
Shell frontage & Frontage error, pp & +2.10 & 3.45 & 31/58\\
Shell shape & Shape penalty & +0.017 & 0.021 & 17/58\\
Room area & Semantic-area error, pp & +1.10 & 1.55 & 14/43\\
Room circulation & Circulation share, pp & +3.70 & 1.74 & 0/43\\
Room shape & Shape penalty & +0.005 & 0.020 & 10/43\\
\bottomrule
\end{tabular}
\end{table}

Frontage removal leaves many winners unchanged. Removing circulation raises
its mean area share from 7.9\% to 11.6\%, but improves semantic-area balance
and access depth. Less circulation can require undesirable room-to-room
transit; these ablations do not measure the private night-route criterion.
Effects depend on admitted candidates: no rotated room pairs and only four
trapezoidal ones. Improvement on a term's own metric establishes
controllability, not independent architectural quality.

\subsection{Shared resource assignment}
We compare global capacity-constrained assignment with independently
selecting the shortest compatible route, holding the verified route options
fixed. An archived three-core floor provides a null control: both methods
serve all wet endpoints at the same total length. Reducing each host's
capacity creates insufficient total inventory. Global assignment leaves
endpoints unserved, while independent selection overloads hosts; both fail
the unchanged admission criteria. A separate feasible microcase isolates
coordination when capacity is sufficient.

\begin{table}[htb]
\caption{Resource controls. The microcase tests assignment validity only;
the archived-floor rows also retain their final wet-route checks.}
\label{tab:capacity-controls}
\centering\small
\begin{tabular}{@{}llrrl@{}}
\toprule Control & Method & Served & Length, m & Valid\\
\midrule
Archived capacity two & Global / independent & 24/24 & 30.04 & yes / yes\\
Stress capacity one & Global & 12/24 & 2.11 & no: unserved\\
& Independent & 24/24 & 30.04 & no: overload\\
Feasible microcase & Global & 2/2 & 2.41 & yes\\
& Independent & 2/2 & 2.00 & no: overload\\
\bottomrule
\end{tabular}
\end{table}

The shorter independent microcase solution is infeasible. Comparing lengths
without resource validity or equal service would therefore reverse the
architectural meaning of the result. These controls justify representing
shared capacities explicitly, while providing no evidence of broad
plumbing-system optimization.

\subsection{Structured selection and repeated-room reuse}
Thirteen of sixteen pools certify a structured-DP/MILP comparison with matching
objectives. Including certification, summed selection time falls from 42.30
to 19.29\,s, but only seven pools become faster. Five whole-generation
requests, repeated twice per arm, show no consistent end-to-end acceleration:
candidate construction and room completion remain substantial. The two hotel
runs do not invoke this DP path.

Hotel reuse shares solved prototypes across equivalent prepared shells and
programs, validating every instance. Three paired repeats per case use cold
processes and alternate arm order.

\begin{table}[htb]
\caption{Repeated-room stage with reuse disabled/enabled. Times are medians
of complete room-stage calls; speedups are medians of paired ratios.}
\label{tab:reuse}
\centering\small
\begin{tabular}{@{}lrrrr@{}}
\toprule Prepared floor & Modules & Calls off/on & Time off/on, s & Speedup\\
\midrule
Standard rectangle & 12 & 12/1 & 0.473/0.167 & 2.77$\times$\\
Mixed rectangle & 12 & 12/3 & 0.409/0.264 & 1.55$\times$\\
Archived L-shaped prefix & 22 & 22/9 & 0.871/0.566 & 1.54$\times$\\
\bottomrule
\end{tabular}
\end{table}

All nine pairs retain identical accepted rooms. The L-shaped row replays a
prepared prefix whose full preparation fails its equipment contract; it is
not an end-to-end measurement. Imports and window/structural/service conditions
limit these stage-level gains.

\paragraph{Optional solar condition.}
Window placement raises bedrooms meeting a two-hour direct-sun target from
8/10 to 10/10 unobstructed, and 10/12 to 12/12 with a synthetic neighbor.
Hotel layouts stay fixed; this is not daylight certification.

\section{Discussion and Conclusion}
\system{} reliably satisfies formal design requirements with competitive
architectural quality against a tool-using agent, especially on the studied
hotel tasks. Human preferences support this setting, not general superiority.
Residential results reveal a trade-off between compact circulation, wet-zone
proximity and private functional routes. This motivates refining the
optimization criteria and their coordination; no single diagnostic provides
a complete architectural judgment.

Geometric search uses DP/MILP and local optimization, without a multistep
LLM agent; the optional language interface compiles the brief. Computational
savings are not established without direct cost comparisons, and stage-level
gains need not accelerate the complete pipeline. Finite search cannot prove
continuous infeasibility; geometric validity alone is not living quality.
Optional solar placement controls direct exposure, not indoor daylight compliance.

\bibliographystyle{splncs04}
\bibliography{references}
\end{document}